\documentclass[a4paper,reqno]{amsart}

\usepackage[T1]{fontenc}
\usepackage[utf8]{inputenc}
\usepackage{graphicx}
\usepackage{amssymb}
\usepackage{amsmath}
\usepackage{amsthm}
\usepackage{amscd}
\usepackage{mathtools}
\usepackage{array}
\usepackage{enumitem}
\usepackage{float}
\usepackage[colorlinks]{hyperref}
\usepackage[noabbrev]{cleveref}
\usepackage{booktabs}
\usepackage{multirow}
\usepackage{tabularx}
\usepackage{ragged2e}
\usepackage{makecell}
\newcolumntype{Y}{>{\RaggedRight\arraybackslash}X}

\makeatletter
\renewcommand{\subsection}{\@startsection{subsection}{2}%
  \z@{.5\linespacing\@plus.7\linespacing}{.35\linespacing}%
  {\normalfont\bfseries}}
\makeatother

\newtheorem{theorem}{Theorem}[section]
\newtheorem{proposition}[theorem]{Proposition}
\newtheorem{lemma}[theorem]{Lemma}
\newtheorem{corollary}[theorem]{Corollary}

\theoremstyle{definition}
\newtheorem{definition}[theorem]{Definition}

\theoremstyle{remark}
\newtheorem{remark}[theorem]{\bf Remark}
\newtheorem*{remark*}{\bfseries Remark}
\numberwithin{equation}{section}

\AddToHook{env/lemma/begin}{\crefalias{theorem}{lemma}}
\AddToHook{env/proposition/begin}{\crefalias{theorem}{proposition}}
\AddToHook{env/corollary/begin}{\crefalias{theorem}{corollary}}
\AddToHook{env/definition/begin}{\crefalias{theorem}{definition}}

\DeclareMathOperator{\add}{add}
\DeclareMathOperator{\Hom}{Hom}
\DeclareMathOperator{\Ext}{Ext}
\DeclareMathOperator{\End}{End}
\DeclareMathOperator{\proj}{proj}
\DeclareMathOperator{\inj}{inj}

\DeclareMathOperator{\modu}{mod}
\DeclareMathOperator{\gldim}{gl.dim}
\newcommand{\D}{\mathcal D}
\newcommand{\Hm}{\mathcal H_m}
\newcommand{\M}{\mathcal M}
\newcommand{\C}{\mathcal C}

\newcommand{\U}{\mathcal U}

\newcommand{\X}{\mathcal X}
\newcommand{\kk}{k}
\newcommand{\perpd}{\perp_{d-1}}

\allowdisplaybreaks

\hypersetup{pdfauthor={Taolue Long, Lingling Yao, and Xiaoxiang Zhang},pdftitle={Higher Cluster Tilting Subcategories in Extended Module Categories}}

\begin{document}

\title[Higher Cluster Tilting in Extended Module Categories]%
  {Higher Cluster Tilting Subcategories\\
   in Extended Module Categories}
\author{Taolue Long}
\author{Lingling Yao}
\author{Xiaoxiang Zhang}
\address[Taolue Long, Lingling Yao, and Xiaoxiang Zhang]{School of Mathematics,\newline
  Southeast University, Nanjing 210096, People's Republic of China}
\email[Taolue Long]{tllong6688@163.com}
\email[Lingling Yao]{llyao@seu.edu.cn}
\email[Xiaoxiang Zhang]{z990303@seu.edu.cn}
\date{}

\begin{abstract}
Let $A$ be a nonzero finite-dimensional algebra over an algebraically
closed field $\kk$, and let $m,d\geq1$ be integers with $\gldim A\leq d$.
We prove that the $m$-extended module category
$\Hm=D^{[1-m,0]}(\modu A)$ admits a $d$-cluster tilting object if and
only if $DA[m-1]\in\U_d(A)$. Here $D$ is $\kk$-duality and
$\U_d(A)$ is the additive closure of the orbit of $A$ under the
shifted Serre functor $\mathbb S[-d]$.
In this case, $\U_d(A)\cap\Hm$ is the unique $d$-cluster tilting
subcategory of $\Hm$.

For a finite connected acyclic quiver $Q$, we determine all pairs
$(m,d)$ with $d\geq2$ for which $\Hm(\kk Q)$ admits a $d$-cluster
tilting subcategory. This occurs precisely when $Q$ is Dynkin and
\mbox{$P_Q(d)\mid(m+d-1)$}. Writing $h$ for the Coxeter number, we have
\mbox{$P_Q(d)=\tfrac{h}{2}(d-1)+1$} if the canonical diagram involution
preserves the orientation of $Q$, and \mbox{$P_Q(d)=h(d-1)+2$} otherwise.
\end{abstract}

\maketitle

\section{Introduction}\label{sec:introduction}

Cluster tilting plays a fundamental role in the categorification of
cluster algebras introduced by Fomin and Zelevinsky
\cite{FominZelevinsky,BMRRT}. Higher cluster tilting subcategories
arise naturally in higher Auslander--Reiten theory and the theory of
higher cluster categories \cite{IyamaAR,IyamaYoshino,Thomas}.
These subcategories possess rich homological structures. In particular,
Geiss, Keller and Oppermann \cite{GeissKellerOppermann} introduced the
notion of $(d+2)$-angulated categories and showed that a $d$-cluster
tilting subcategory of a triangulated category which is stable under
the $d$-th power of the suspension functor carries a natural
$(d+2)$-angulated structure. Subsequently, Jasso \cite{JassoAbelian}
introduced the notion of $d$-abelian categories and proved that every
$d$-cluster tilting subcategory of an abelian category is $d$-abelian.
In view of these results, a natural question is to determine which
finite-dimensional algebras admit $d$-cluster tilting subcategories
in their module categories. Darp\"o and Iyama \cite{DarpoIyama}
answered this question for self-injective Nakayama algebras.
Vaso \cite{VasoDirected,VasoRadical} established existence criteria
for $d$-cluster tilting subcategories over acyclic Nakayama algebras
with homogeneous relations and radical square zero algebras.

Recently, extended module categories have attracted considerable
attention in the representation theory of finite-dimensional algebras.
Let $A$ be a nonzero finite-dimensional algebra over a field $\kk$,
and let $\D=D^b(\modu A)$ denote the bounded derived category of
finitely generated right $A$-modules. For a positive integer $m$,
the \emph{$m$-extended module category} of $A$ is the full subcategory
of $\D$ given by
\[
 \Hm(A)=\D^{[1-m,0]}
 =\{X\in\D\mid H^i(X)=0\text{ for }i\notin[1-m,0]\}.
\]
When $A$ is clear from the context, we write $\Hm$ for $\Hm(A)$.
It is the $m$-extended heart of the standard $t$-structure on $\D$ and
carries a natural extriangulated structure. In particular,
$\mathcal H_1=\modu A$. Thus, extended module categories provide a
natural setting for generalizing classical results in the representation
theory of finite-dimensional algebras.

Over an algebraically closed field, Gupta \cite[Theorem~4.1]{Gupta}
established a correspondence between isomorphism classes of basic
$(m+1)$-term silting complexes in $K^b(\proj A)$ and functorially
finite positive torsion classes in $\Hm$. Zhou \cite{Zhou}
developed Auslander--Reiten theory for extended module categories and
introduced the notion of $\tau_{[m]}$-tilting pairs. In particular, he
established bijections among isomorphism classes of basic
$\tau_{[m]}$-tilting pairs, isomorphism classes of basic $(m+1)$-term
silting complexes and functorially finite $s$-torsion pairs in $\Hm$
\cite{Zhou}.
Subsequently, Gupta and Zhou \cite{GuptaZhou} established a bijection
between left-finite semibricks in $\Hm$ and $(m+1)$-term simple-minded
collections in $\D$. For more work on $m$-extended module
categories, see \cite{Hiramae,JorgensenKlapprothSen,LiuZhou,Mochizuki,Rundsveen,WeiZhou,XiangZhuang}.

Motivated by these results, we study $d$-cluster tilting subcategories
of $m$-extended module categories. We first prove that if
$\gldim A\leq d$ and $\Hm$ admits a $d$-cluster tilting object, then
$\Hm$ has a unique $d$-cluster tilting subcategory.

To state this result, we write
\[
 D=\Hom_{\kk}(-,\kk),\qquad
 \mathbb S_d=\mathbb S[-d],\qquad
 \U_d(A)=\add\{\mathbb S_d^j A\mid j\in\mathbb Z\},
\]
where $\mathbb S$ is the Serre functor of $\D$.

\begin{theorem}[\Cref{thm:window-uniqueness}\textup{(\ref{it:unique-conclusion})}]\label{thm:intro-uniqueness}
Let $m,d\geq1$ be integers and assume $\gldim A\leq d$.
Suppose that $\mathcal H_m$ admits a $d$-cluster tilting object $T$, and put
$\C=\add T$. The subcategory $\C$ is the unique $d$-cluster tilting subcategory of
$\mathcal H_m$. In this case, $\C=\U_d(A)\cap\mathcal H_m$.
\end{theorem}

We next give a necessary and sufficient condition for $\Hm$ to admit
a $d$-cluster tilting subcategory with an additive generator.

\begin{theorem}[\Cref{thm:canonical-orbit-window}]\label{thm:intro-orbit}
Let $m,d\geq1$ be integers and assume $\gldim A\leq d$.
The category $\mathcal H_m$
admits a $d$-cluster tilting object if and only if
$
 DA[m-1]\in\U_d(A).
$
\end{theorem}

Under the same assumption $\gldim A\leq d$, if $\modu A$ admits a
$d$-cluster tilting object, then $\Hm$ admits one if and only if
$d\mid(m-1)$ (\Cref{cor:finite-window-existence}).

Finally, let $B=\kk Q$ be the path algebra of a finite connected acyclic
quiver $Q$ over an algebraically closed field $\kk$. For $d\geq2$, we
classify the $d$-cluster tilting subcategories of $\Hm(B)$.
We show that such subcategories occur only in Dynkin type.
For Dynkin $Q$, the admissible pairs $(m,d)$ depend only on the
Coxeter number $h$ and on whether the diagram involution $\omega$
in \Cref{tab:dynkin-involutions} preserves the orientation of $Q$.
We denote this condition by $\omega(Q)=Q$.

\begin{theorem}[\Cref{thm:typea-classification}]\label{thm:intro-typea}
Let $m\geq1$ and $d\geq2$. The category $\Hm(B)$ admits a
$d$-cluster tilting subcategory if and only if $Q$ is Dynkin and
$P_Q(d)\mid m+d-1$, where
\[
 P_Q(d)=
 \begin{cases}
 \dfrac{h}{2}(d-1)+1,&\omega(Q)=Q,\\[3pt]
 h(d-1)+2,&\omega(Q)\ne Q.
 \end{cases}
\]
Whenever it exists, this subcategory is unique
and equals $\U_d(B)\cap\Hm(B)$.
\end{theorem}

\section{Preliminaries}\label{sec:prelim}
Throughout this paper, $A$ is a nonzero finite-dimensional algebra over an algebraically
closed field $\kk$.
Write $\modu A$ for the category of finitely generated right $A$-modules.
Denote  by $\proj A$ (resp. $\inj A$) the subcategory of $\modu A$ consisting of projective (resp. injective) modules.
Let $\D=D^b(\modu A)$ be the
bounded derived category of $\modu A$. We regard each
module $X\in\modu A$ as a stalk complex concentrated in degree zero.
Thus, for $s\in\mathbb Z$, the shift $X[s]$ has $H^{-s}(X[s])\cong X$.
For $a\in\mathbb Z$, write $\D^{\leq a}$ and $\D^{\geq a}$ for the
subcategories with cohomology concentrated in degrees $\leq a$ and $\geq a$,
respectively, and $\tau^{\leq a}$ and $\tau^{\geq a}$ for the corresponding
truncation functors.
For integers $a\leq b$, set $\D^{[a,b]}=\D^{\geq a}\cap\D^{\leq b}$.

Let $m,d\geq1$ be integers. We write $\Hm=\D^{[1-m,0]}$ for the
$m$-extended module category and use $d$ for the cluster tilting degree.
For a quiver $Q$, $n$
denotes the number of its vertices. We write $D=\Hom_{\kk}(-,\kk)$ for
vector-space duality.

All subcategories considered in this paper are full and additive.
For a subcategory $\X\subseteq\D$, set
\begin{align*}
 {}^{\perpd}\X
   &=\{Y\in\D\mid
       \Hom_{\D}(Y,\X[i])=0\text{ for }1\leq i<d\},\\
 \X^{\perpd}
   &=\{Y\in\D\mid
       \Hom_{\D}(\X,Y[i])=0\text{ for }1\leq i<d\}.
\end{align*}
Here, for example, $\Hom_{\D}(Y,\X[i])=0$ means
$\Hom_{\D}(Y,X[i])=0$ for every $X\in\X$.  The analogous convention is used
when the subcategory occurs in the first variable.

For an object $T$, let $\add T$ denote the subcategory of objects
isomorphic to direct summands of finite direct sums of copies of $T$.

For cluster tilting in triangulated categories and in module categories,
we use the definitions of Iyama--Yoshino~\cite[\S3]{IyamaYoshino}
and Iyama~\cite[Definition~1.1]{IyamaHigher}, respectively.

\begin{definition}[{\cite[\S3]{IyamaYoshino}}]\label{def:derived}
Let $\mathcal T$ be a Hom-finite triangulated category. A
subcategory $\U\subseteq\mathcal T$ is a \emph{$d$-cluster tilting
subcategory} if it is functorially finite and
\[
\begin{aligned}
 \U
 &=\{X\in\mathcal T\mid
      \Hom_{\mathcal T}(X,\U[i])=0,\ 1\leq i<d\},\\
 \U
 &=\{X\in\mathcal T\mid
      \Hom_{\mathcal T}(\U,X[i])=0,\ 1\leq i<d\}.
\end{aligned}
\]
\end{definition}

\begin{definition}\label{def:absolute}
A subcategory $\M\subseteq\modu A$ is called a \emph{$d$-cluster tilting
subcategory of $\modu A$} if it is functorially finite in $\modu A$
and satisfies
\[
 \M={}^{\perpd}\M\cap\modu A
    =\M^{\perpd}\cap\modu A.
\]
An object $M\in\modu A$ is called a \emph{$d$-cluster tilting object} if
$\add M$ is a $d$-cluster tilting subcategory of $\modu A$.
\end{definition}

Following Iyama \cite[\S1.1]{IyamaHigher}, we call a $d$-cluster tilting
subcategory of the whole module category $\modu A$ \emph{absolute}.
In particular, every absolute $d$-cluster tilting subcategory contains
$\proj A$ and $\inj A$.
When $\gldim A\leq d$, let $\mathbb S=-\otimes_A^{\mathbf L}DA$ denote
the Serre functor of $\D$.  Set
\[
 \mathbb S_d=\mathbb S[-d],\qquad
 \U_d(A)=\add\{\mathbb S_d^\ell A\mid\ell\in\mathbb Z\}\subseteq\D.
\]

\begin{theorem}[{\cite{IyamaHigher}}]\label{thm:iyama-known}
Assume $\gldim A\leq d$ and let $\M\subseteq\modu A$ be an absolute
$d$-cluster tilting subcategory.
\begin{enumerate}[label=\textup{(\arabic*)},ref=\arabic*]
\item The subcategory
$
 \M[d\mathbb Z]=\add\{X[qd]\mid X\in\M,\ q\in\mathbb Z\}
$
is a $d$-cluster tilting subcategory of $\D$.
\item\label{it:iyama-orbit} If $\M$ has an additive generator $M$, so that
$\M=\add M$, then $\U_d(A)=\M[d\mathbb Z]$.
\end{enumerate}
\end{theorem}

We now define $d$-cluster tilting subcategories in the $m$-extended module
category $\mathcal H_m$.

\begin{definition}\label{def:relative}
A subcategory $\C\subseteq\mathcal H_m$ is called a
\emph{$d$-cluster tilting subcategory of the $m$-extended category
$\mathcal H_m$} if it is functorially finite in $\mathcal H_m$ and satisfies
\begin{equation}\label{eq:relative}
 \C={}^{\perpd}\C\cap\mathcal H_m
    =\C^{\perpd}\cap\mathcal H_m.
\end{equation}
An object $T\in\mathcal H_m$ is a
\emph{$d$-cluster tilting object of $\mathcal H_m$} if $\add T$ has this
property.
\end{definition}

Since $\mathcal H_m$ is a full subcategory of $\D$, we have
$\Hom_{\mathcal H_m}(X,Y)=\Hom_{\D}(X,Y)$ for $X,Y\in\mathcal H_m$.
We call a subcategory $\X\subseteq\D$ \emph{$d$-rigid} if
$\Hom_{\D}(X,Y[i])=0$ for all $X,Y\in\X$ and $1\leq i<d$.

\begin{lemma}[{\cite[Corollary~A.3]{BroomheadPauksztelloPloog}}]\label{lem:add-ff}
If $\mathcal A$ is a Hom-finite $\kk$-linear Krull--Schmidt category and
$T\in\mathcal A$, then $\add T$ is functorially finite in $\mathcal A$
.
\end{lemma}

\section{Necessary conditions for existence}
\label{sec:universal}

In this section, we establish some necessary conditions for the existence of a $d$-cluster tilting subcategory of $\mathcal H_m$.

Recall that the projective and injective objects of $\mathcal H_m$ are
those in $\proj A$ and $(\inj A)[m-1]$, respectively
\cite[Lemma~3.1]{Zhou}. In the following lemma, we prove that these projective
and injective objects belong to every $d$-cluster tilting subcategory of
$\mathcal H_m$.

\begin{lemma}\label{thm:boundary}
If $\C$ is a $d$-cluster tilting subcategory of $\mathcal H_m$, then
\begin{equation}\label{eq:forced-boundary}
  \proj A\subseteq\C,
  \qquad
  (\inj A)[m-1]\subseteq\C.
\end{equation}
\end{lemma}

\begin{proof}
Let $P$ be projective.  For $C\in\C$ and $1\leq i<d$, we have
\[
 \Hom_{\D}(P,C[i])
 \cong\Hom_A(P,H^iC)=0
\]
by \cite[Remark~21, p.~35]{MurfetDerived}.  Hence
$P\in{}^{\perpd}\C\cap\mathcal H_m=\C$.

Let $I$ be injective.  For $C\in\C$ and $1\leq i<d$,
\[
 \Hom_{\D}(C,I[m-1+i])
 \cong\Hom_A(H^{-m+1-i}C,I)=0,
\]
since $-m+1-i<-(m-1)$.
Thus $I[m-1]\in\C^{\perpd}\cap\mathcal H_m=\C$.
\end{proof}

\begin{corollary}\label{cor:ext-obstruction}
Suppose $2\leq m\leq d$ and $\mathcal H_m$ has a
$d$-cluster tilting subcategory $\C$. Then
\begin{equation}\label{eq:ext-obstruction}
 \Ext_A^j(I,P)=0
 \qquad
 (0\leq j\leq d-m)
\end{equation}
for every $I\in \operatorname{inj}A$ and  $P\in\operatorname{proj}A$.
In particular, there is no nonzero projective-injective module in $\modu A$.
\end{corollary}

\begin{proof}
By \Cref{thm:boundary}, both $I[m-1]$ and $P$ belong to $\C$.  For
$0\leq j\leq d-m$, put $i=m-1+j$, so $1\leq i<d$.
Thus, by $d$-rigidity of $\C$, we have $\Ext_A^j(I,P)=\Hom_{\D}(I[m-1],P[i])=0$.
If $E$ is nonzero projective-injective, taking $I=P=E$ and $j=0$ contradicts
$\End_A(E)\neq0$.
\end{proof}

\begin{corollary}\label{cor:hereditary-window-bound}
Let $A$ be hereditary, and let
$m,d\ge 2$. If $\mathcal H_m$ admits a $d$-cluster tilting
subcategory $\C$, then $d\le m$.
\end{corollary}

\begin{proof}
Suppose, to the contrary, that $d>m$. 
Choose a nonzero injective module $I$. By \Cref{thm:boundary},
$I[m-1]\in\C$ and every projective module $P$ belongs to $\C$.
If $I$ is projective, then it follows from \Cref{cor:ext-obstruction} with $P=I$ and $j=0$ that $\operatorname{End}_A(I)=0$, a contradiction.

Hence $I$ is not projective. Then there exists an exact sequence
\[
0\longrightarrow K\longrightarrow P_0\longrightarrow I\longrightarrow 0
\]
where $P_0$ is projective. Since $A$ is hereditary, the submodule
$K$ of the projective module $P_0$ is projective, and hence $K\in\C$.
The sequence does not
split, since otherwise $I$ would be a direct summand of $P_0$ and hence
projective. This exact sequence therefore represents a nonzero element of $\operatorname{Ext}^1_A(I,K)$.
This contradicts \Cref{cor:ext-obstruction}. Thus $d>m$ is
impossible, and hence $d\le m$.
\end{proof}

\begin{proposition}\label{prop:stalk-only}
Let $\M\subseteq\modu A$ be an absolute $d$-cluster tilting subcategory.  For $m\geq2$, if $\M$ is viewed as a subcategory of $\mathcal H_m$, then it is not a
$d$-cluster tilting subcategory of $\mathcal H_m$.
\end{proposition}

\begin{proof}
The objects of $\M$ are modules concentrated in degree zero.
By \Cref{thm:boundary}, every $d$-cluster tilting subcategory of
$\mathcal H_m$ contains $I[m-1]$ for every nonzero injective module $I$.
Hence $\M$ is not a $d$-cluster tilting subcategory of $\mathcal H_m$.
\end{proof}

\begin{theorem}
\label{thm:no-small-lift}
Let $m\geq2$ and $\M$ be a $d$-cluster tilting subcategory of $\modu A$.
If there exists a $d$-cluster tilting subcategory $\C$ of
$\mathcal H_m$ satisfying $\C\cap\modu A=\M$, then $d<m$.
\end{theorem}

\begin{proof}
Suppose, to the contrary, that $d\geq m$.
Choose a nonzero injective module $I$. Since $\M$ is a
$d$-cluster tilting subcategory of $\modu A$,
$I\in\M\subseteq\C$. By \Cref{thm:boundary}, we also have $I[m-1]\in\C$.  The integer $i=m-1$ lies in $1\leq i<d$, but $\Hom_{\D}(I[m-1],I[i])=\End_A(I)\neq0$,
contradicting the definition of a $d$-cluster tilting subcategory.
Hence $d<m$.
\end{proof}

\section{Existence and uniqueness under a global dimension bound}
\label{sec:block}

In this section, we assume that $m\geq1$, $d\geq1$, and $\gldim A\leq d$.
Recall that $\mathbb S_d=\mathbb S[-d]$, where $\mathbb S$ is the Serre
functor of $\D$, and that $\U_d(A)=\add\{\mathbb S_d^\ell A\mid\ell\in\mathbb Z\}$.
We begin with a uniqueness result for $d$-cluster tilting subcategories of
$\mathcal H_m$.

\begin{theorem}[Translation orbits and uniqueness]\label{thm:window-uniqueness}
Suppose that
$\mathcal H_m$ admits a $d$-cluster tilting object $T$.
Set $\C=\add T$ and let $N$ be the number of isomorphism classes of
indecomposable objects in $\C$.
Then the following statements hold:
\begin{enumerate}[label=\textup{(\arabic*)},ref=\arabic*]
\item\label{it:unique-local}
For every indecomposable object $X\in\C$,
\begin{equation}\label{eq:unique-local-step}
 \begin{cases}
 \mathbb S_d X\in\C,& X\notin\proj A,\\
 \mathbb S_d X\in(\inj A)[-d],& X\in\proj A.
 \end{cases}
\end{equation}
In particular, $\mathbb S_d X\notin\mathcal H_m$ if and only if $X\in\proj A$.
\item\label{it:unique-escape}
For every nonzero object $X\in\mathcal H_m$, we have $\mathbb S_d^N X\notin\mathcal H_m$.
\item\label{it:unique-projective}
For every indecomposable $X\in\C$, there exists $0\leq r<N$ such that
\begin{equation}\label{eq:unique-terminal-projective}
 X,\mathbb S_d X,\ldots,\mathbb S_d^r X\in\C,
 \qquad \mathbb S_d^r X\in\proj A.
\end{equation}
\item\label{it:unique-conclusion}
The subcategory $\C$ is the unique $d$-cluster tilting subcategory of
$\mathcal H_m$. In this case, $\C=\U_d(A)\cap\mathcal H_m$.
\end{enumerate}
\end{theorem}

\begin{proof}
Since $\C=\add T$ and $\D$ is Krull--Schmidt, we have $N<\infty$.
By \cite[Proposition~5.4(a)]{IyamaHigher},
$\mathbb S_d(\D^{\geq a})\subseteq\D^{\geq a}$ for every $a\in\mathbb Z$, and hence $\mathbb S_d(\D^{\geq -m+1})\subseteq\D^{\geq -m+1}$.
Let $X\in\D^{\leq0}$.
Then $X$ is isomorphic to a bounded-above
complex $P^\bullet$ of projective modules with $P^i=0$ for all $i>0$.
Applying $\mathbb S$ to $P^\bullet$, we have
\[
 \mathbb SX\cong \mathbb S P^\bullet
 =\bigl(\cdots\longrightarrow\nu P^{-1}
 \longrightarrow\nu P^0\longrightarrow0
 \longrightarrow\cdots\bigr),
\]
where $\nu$ is the Nakayama functor of $\operatorname{mod}A$.
So
$\mathbb S(\D^{\leq0})\subseteq\D^{\leq0}$ and hence
$\mathbb S_d(\D^{\leq0})\subseteq\D^{\leq d}$.
Together with $\mathbb S_d(\D^{\geq -m+1})\subseteq\D^{\geq -m+1}$, we have
\begin{equation}\label{eq:unique-amplitude}
 \mathbb S_d(\mathcal H_m)\subseteq\D^{[-m+1,d]}.
\end{equation}

Let $\mathcal B$ be any $d$-cluster tilting subcategory of
$\mathcal H_m$.  By \Cref{thm:boundary},
\[
 \proj A\subseteq\mathcal B,
 \qquad
 (\inj A)[m-1]\subseteq\mathcal B.
\]
For $Y,Z\in\mathcal B$ and $1\leq i<d$, Serre duality yields
\[
\begin{aligned}
 \Hom_{\D}(Z,\mathbb S_d Y[i])
   &\cong D\Hom_{\D}(Y,Z[d-i])=0,\\
 \Hom_{\D}(\mathbb S_d^{-1} Y,Z[i])
   &\cong D\Hom_{\D}(Z,Y[d-i])=0.
\end{aligned}
\]
Therefore, for any $ Y\in\mathcal B$,
\begin{equation}\label{eq:unique-orbit-closure}
 \mathbb S_d^{\pm1} Y\in\mathcal H_m
 \quad\Longrightarrow\quad \mathbb S_d^{\pm1} Y\in\mathcal B.
\end{equation}

\smallskip
\noindent\textup{(\ref{it:unique-local})}
Let $X\in\C$ be indecomposable.  Since $A\in\C$, we have
\[
 H^j(\mathbb S_d X)\cong\Hom_{\D}(A,\mathbb S_d X[j])
 \cong D\Hom_{\D}(X,A[d-j])=0
 \qquad(1\leq j<d).
\]
By \cite[Lemma~5.2(a)]{IyamaHigher} and the indecomposability of $\mathbb S_d X$,
either $\mathbb S_d X\in\D^{\leq0}$ or $\mathbb S_d X\in\D^{\geq d}$.
Suppose $\mathbb S_d X\in\D^{\geq d}$.
Since $\gldim A\leq d$ and $X\in\C\subseteq\D^{\leq0}$,
$X$ is isomorphic to a bounded
complex $P^\bullet$ of projective modules with $P^i=0$ for all $i>0$.  For some integer $\ell\geq1$, we can write
\[
 X\cong P^\bullet=
 \bigl(0\longrightarrow\underset{-\ell}{P^{-\ell}}
 \longrightarrow\cdots\longrightarrow\underset{-1}{P^{-1}}
 \longrightarrow\underset{0}{P^0}\longrightarrow0\bigr).
\]

Then we have 
\[
 \mathbb S_d X\cong\mathbb S_d P^\bullet=
 \bigl(0\longrightarrow\underset{d-\ell}{\nu P^{-\ell}}
 \longrightarrow\cdots\longrightarrow\underset{d-1}{\nu P^{-1}}
 \longrightarrow\underset{d}{\nu P^0}\longrightarrow0\bigr).
\]
All terms are injective, and the complex is exact in every degree
less than $d$ because $\mathbb S_d X\in\D^{\geq d}$.
Therefore $\mathbb S_d X\cong I[-d]$ for some injective module $I$.
Thus $X\cong\mathbb S^{-1}I$ is projective.  Consequently, if $X\notin\proj A$, then $\mathbb S_d X\in\D^{\leq0}$, and it follows from \eqref{eq:unique-amplitude} and \eqref{eq:unique-orbit-closure} that $\mathbb S_d X\in\C$.  For every nonzero projective module $P$,
\begin{equation}\label{eq:unique-projective-exit}
 \mathbb S_d P=(\mathbb SP)[-d]\in(\inj A)[-d]\subseteq\D^{\geq d},
\end{equation}
and $\mathbb S_d P\notin\mathcal H_m$.  This proves \textup{(\ref{it:unique-local})}.

\smallskip
\noindent\textup{(\ref{it:unique-escape})}
For an indecomposable injective module $I$, put $J=I[m-1]\in\C$.
Writing $P=\mathbb S^{-1}I$, we have
$
 \mathbb S_d^{-1} J=P[m+d-1]\notin\mathcal H_m.
$
Let $$J,\ \mathbb S_d J,\ \mathbb S_d^2 J, \ldots,\ \mathbb S_d^q J$$ be a sequence lying in $\mathcal H_m$.
There is no repetitions in this sequence. In fact,
if
$\mathbb S_d^a J\cong \mathbb S_d^b J$ with $0\leq a<b$ in this sequence, then
$\mathbb S_d^{b-a-1} J\cong \mathbb S_d^{-1} J$, which is a contradiction.
By \textup{(\ref{it:unique-local})}, this sequence also lies in $\mathcal{C}$, and hence $q+1\leq N$.
Suppose $q$ is maximal such that this sequence has the largest length. Then $\mathbb S_d^{q} J$ is projective and $\mathbb S_d^{q+1} J\in(\inj A)[-d]$. Otherwise, $\mathbb S_d^{q+1} J$ belongs to the sequence, which contradicts to the maximality of $q$.
Thus 
\begin{equation}\label{eq:unique-injective-bound}
 \mathbb S_d^N\bigl(DA[m-1]\bigr)\in\D^{\geq d}.
\end{equation}

Now let $0\neq X\in\mathcal H_m$, and choose $0\leq p\leq m-1$
such that $H^{-p}(X)\neq0$.  Since $DA$ is an injective cogenerator
and $\mathbb S_d$ is an autoequivalence,
\[
\Hom_{\D}\bigl(\mathbb S_d^N X,\mathbb S_d^N(DA[p])\bigr)\cong
\Hom_{\D}(X,DA[p])\cong
  DH^{-p}(X)\neq 0
\]
On the other hand, it follows from \eqref{eq:unique-injective-bound} that
\[
 \mathbb S_d^N(DA[p])
 =\mathbb S_d^N\bigl(DA[m-1]\bigr)[p-m+1]
 \in\D^{\geq d+m-1-p}\subseteq\D^{\geq1}.
\]
If $\mathbb S_d^N X\in\mathcal H_m\subseteq\D^{\leq0}$,
then $\Hom_{\D}\bigl(\mathbb S_d^N X,\mathbb S_d^N(DA[p])\bigr)=0$
 by the orthogonality of the standard
$t$-structure, a contradiction.  This proves \textup{(\ref{it:unique-escape})}.

\smallskip
\noindent\textup{(\ref{it:unique-projective})}
Let $X\in\C$ be indecomposable.  If $X,\mathbb S_d X,\ldots,\mathbb S_d^{N-1} X$ are not projective, then by applying \textup{(\ref{it:unique-local})} repeatedly we obtain $\mathbb S_d^N X\in\C\subseteq\mathcal H_m$, contradicting \textup{(\ref{it:unique-escape})}.  Let $r$ be the first index
for which $\mathbb S_d^r X$ is projective. And this  proves \textup{(\ref{it:unique-projective})}.

\smallskip
\noindent\textup{(\ref{it:unique-conclusion})}
Let $\C'$ be any $d$-cluster tilting subcategory of $\mathcal H_m$.
For an indecomposable $X\in\C$, 
there exists $0\leq r<N$ such that
$
	X,\mathbb S_d X,\ldots,\mathbb S_d^r X\in\C$ and
	$\mathbb S_d^r X\in\proj A$
by
\textup{(\ref{it:unique-projective})}.  Since $\mathbb S_d^r X\in\proj A \subseteq\C'$, we can apply \eqref{eq:unique-orbit-closure} repeatedly along this finite sequence to conclude that $X\in\C'$.  Hence $\C\subseteq\C'$.
For $Y\in\C'$, since $\C\subseteq\C'$ and $\C'$ is $d$-rigid, we have $\Hom_{\D}(\C,Y[i])=0$ for $1\leq i<d$, whence $Y\in\C$ by \Cref{def:relative}.  Thus $\C'=\C$.

By \textup{(\ref{it:unique-projective})}, each indecomposable $X\in\C$
is isomorphic to $\mathbb S_d^{-r}P$ for some $r\geq0$ and $P\in\proj A$,
so $\C\subseteq\U_d(A)$.  By \cite[Proposition~5.7(a)]{IyamaHigher},
$\U_d(A)$ is $d$-rigid.  Hence every $Y\in\U_d(A)\cap\mathcal H_m$
satisfies $\Hom_{\D}(\C,Y[i])=0$ for $1\leq i<d$, and therefore
$Y\in\C$ by \Cref{def:relative}.  Thus $\C=\U_d(A)\cap\mathcal H_m$.
\end{proof}

\begin{lemma}\label{lem:window-restriction-boundary}
Let $\U$ be a
$d$-cluster tilting subcategory of $\D$, and put $\C=\U\cap\mathcal H_m$.
Then $\C$ is a $d$-cluster tilting subcategory of $\mathcal H_m$ if and only if
\[
 A\in\U \qquad\text{and}\qquad DA[m-1]\in\U.
\]
\end{lemma}

\begin{proof}
When $d=1$, we have $\U=\D$ and $\C=\mathcal H_m$, so the conclusion follows.

Now assume $d\geq2$. If $\C$ is a $d$-cluster tilting subcategory in $\mathcal H_m$, then by \Cref{thm:boundary} we have $A,DA[m-1]\in\C$.
Hence both objects belong to $\U$.

Conversely, assume $A,DA[m-1]\in\U$ and let $Y\in\U$. By the $d$-rigidity of $\U$, for $1\leq i<d$ we have
\[
 H^i(Y)\cong\Hom_{\D}(A,Y[i])=0,\qquad
 DH^{1-m-i}(Y)\cong\Hom_{\D}(Y,DA[m-1+i])=0.
\]
Since $H^i(Y)=0$ for $1\leq i<d$, we can apply
\cite[Lemma~5.2(a)]{IyamaHigher} to $Y$. We thus obtain the decomposition
\[
 Y\cong Z\oplus Y_+,\qquad
 Z=\tau^{\leq0}Y,\qquad Y_+=\tau^{\geq d}Y.
\]
Thus $Z$ has the same cohomology as $Y$ in degrees $\leq0$, and
$Y_+\in\D^{\geq d}$.

Consider $Z[1-m-d]$. For $1\leq j<d$, we have
\[
 H^j(Z[1-m-d])=H^{1-m-(d-j)}(Z)=H^{1-m-(d-j)}(Y)=0,
\]
since $1\leq d-j<d$. By \cite[Lemma~5.2(a)]{IyamaHigher},
$Z[1-m-d]\cong V\oplus W$ with $V\in\D^{\leq0}$ and $W\in\D^{\geq d}$.
Set $Y_-=V[m+d-1]$ and $Y_0=W[m+d-1]$. Shifting back by $[m+d-1]$, we obtain
\[
 Z\cong Y_-\oplus Y_0,\qquad
 Y_-\in\D^{\leq1-m-d},\qquad Y_0\in\D^{\geq1-m}.
\]
Since $Y_0$ is a summand of $Z\in\D^{\leq0}$, we have
$Y_0\in\D^{[1-m,0]}=\mathcal H_m$. Substituting the decomposition of $Z$ into that of $Y$, we find that $Y\cong Y_-\oplus Y_0\oplus Y_+$.
In particular, $Y_0$ is a summand of $Y\in\U$, so $Y_0\in\C$.

For any $X\in\mathcal H_m$ and $1\leq i<d$, it is easy to check that
\[
\begin{aligned}
 \Hom_{\D}(X,Y_+[i])&=\Hom_{\D}(Y_-,X[i])=0,\\
 \Hom_{\D}(Y_+,X[i])&=\Hom_{\D}(X,Y_-[i])=0.
\end{aligned}
\]

We now show that $\C={}^{\perpd}\C\cap\mathcal H_m=\C^{\perpd}\cap\mathcal H_m$.
For $C,C'\in\C$ and
$1\leq i<d$, we have $\Hom_{\D}(C,C'[i])=0$ because $\C\subseteq\U$
and $\U$ is $d$-rigid. Since $\C\subseteq\mathcal H_m$, we obtain both
$\C\subseteq{}^{\perpd}\C\cap\mathcal H_m$ and
$\C\subseteq\C^{\perpd}\cap\mathcal H_m$.

For the first reverse inclusion, let $X\in{}^{\perpd}\C\cap\mathcal H_m$.
For every $Y\in\U$, write
\[
 Y\cong Y_-\oplus Y_0\oplus Y_+,\qquad Y_0\in\C.
\]
{\emergencystretch=2em\relax For $1\leq i<d$, it follows from the above vanishings that $\Hom_{\D}(X,Y[i])\cong\Hom_{\D}(X,Y_0[i])=0$, where the last equality holds because $Y_0\in\C$.
Thus $X\in{}^{\perpd}\U=\U$. Since $X\in\mathcal H_m$, we get $X\in\C$.\par}

For the second reverse inclusion, let $X\in\C^{\perpd}\cap\mathcal H_m$.
For every $Y\in\U$, write
\[
 Y\cong Y_-\oplus Y_0\oplus Y_+,\qquad Y_0\in\C.
\]
For $1\leq i<d$, we have
\[
 \Hom_{\D}(Y,X[i])\cong\Hom_{\D}(Y_0,X[i])=0,
\] where the isomorphism follows from the vanishings for $Y_-$ and $Y_+$ and the equality from $Y_0\in\C$. Hence $X\in\U^{\perpd}=\U$, and again $X\in\C$.
Combining these inclusions, we obtain ${}^{\perpd}\C\cap\mathcal H_m=\C=\C^{\perpd}\cap\mathcal H_m$.

It remains to show that $\C$ is functorially finite in $\mathcal H_m$.
Let $X,X'\in\mathcal H_m$ and consider maps $X\xrightarrow{a}Y\xrightarrow{b}X'$
with $Y\in\U$. Write $Y\cong Y_-\oplus Y_0\oplus Y_+$ as above, with
$Y_0\in\C$. For $s\in\{-,0,+\}$, let $\iota_s:Y_s\to Y$ and
$p_s:Y\to Y_s$ be the inclusion and projection.
Since $1_Y=\iota_-p_-+\iota_0p_0+\iota_+p_+$, we have
\[
 ba=(b\iota_-)(p_-a)+(b\iota_0)(p_0a)+(b\iota_+)(p_+a).
\]
By the orthogonality of the standard $t$-structure, we have $\Hom_{\D}(\D^{\leq n},\D^{\geq n+1})=0$ for every integer $n$. Since $Y_-\in\D^{\leq1-m-d}$ and
$X'\in\D^{\geq1-m}$, the map $b\iota_-:Y_-\to X'$ is zero.
Likewise, $X\in\D^{\leq0}$ and $Y_+\in\D^{\geq d}$, so the map
$p_+a:X\to Y_+$ is zero. Thus the first and third terms vanish, and
\[
 ba=(b\iota_0)(p_0a).
\]
Thus a morphism in $\mathcal H_m$ factors through $Y$ if and only if it
factors through its direct summand $Y_0$, where the reverse implication
follows from $p_0\iota_0=1_{Y_0}$.

Fix $X\in\mathcal H_m$. Since $\U$ is functorially finite in $\D$,
take a right $\U$-approximation $f:Y\to X$. For each $C\in\C$ and
each map $u:C\to X$, there is a map $h:C\to Y$ such that $u=fh$.
Both $C$ and $X$ lie in $\mathcal H_m$. By the preceding argument, we have
$u=(f\iota_0)(p_0h)$. Thus every such $u$ factors through
$f\iota_0:Y_0\to X$. Since $Y_0\in\C$, this is a right
$\C$-approximation of $X$.

For a left $\U$-approximation $g:X\to Y'$, write
$Y'\cong Y'_-\oplus Y'_0\oplus Y'_+$ and let $\iota'_0$ and $p'_0$
be the inclusion and projection for $Y'_0$. For each $C\in\C$ and each
map $v:X\to C$, there is a map $k:Y'\to C$ such that $v=kg$.
Applying the same formula to $X\xrightarrow{g}Y'\xrightarrow{k}C$, we obtain $v=(k\iota'_0)(p'_0g)$. Since $Y'_0\in\C$, the map $p'_0g:X\to Y'_0$
is a left $\C$-approximation of $X$. Hence $\C$ is functorially finite
in $\mathcal H_m$, completing the proof.
\end{proof}

We now apply \Cref{lem:window-restriction-boundary} to $\U_d(A)$ and show that $\U_d(A)\cap\mathcal H_m$ also has a finite additive generator whenever the boundary condition holds.

\begin{theorem}\label{thm:canonical-orbit-window}
The category $\mathcal H_m$
admits a $d$-cluster tilting object if and only if
\[
 DA[m-1]\in\U_d(A).
\]
In this case $\U_d(A)$ is a $d$-cluster tilting subcategory of $\D$, and
$\U_d(A)\cap\mathcal H_m$ is the unique $d$-cluster tilting subcategory
of $\mathcal H_m$.
\end{theorem}

\begin{proof}
Suppose first that $\mathcal H_m$ admits a $d$-cluster tilting object $T$.
We have $DA[m-1]\in\add T$ by \Cref{thm:boundary} if $d\geq2$ and by
$\add T=\mathcal H_m$ if $d=1$. By
\Cref{thm:window-uniqueness}\textup{(\ref{it:unique-conclusion})},
$\add T=\U_d(A)\cap\mathcal H_m$. Hence $DA[m-1]\in\U_d(A)$.

Conversely, assume $DA[m-1]\in\U_d(A)$. Since $\gldim A\leq d$, it follows from \cite[Proposition~5.4(a)]{IyamaHigher} that $\mathbb S_d(\D^{\geq0})\subseteq\D^{\geq0}$, and hence $\mathbb S_d$ preserves $\D^{\geq a}$ for every $a\in\mathbb Z$.
Since $\mathbb S_d A\cong DA[-d]\in\D^{\geq d}$, it follows that $\mathbb S_d^q A\in\D^{\geq d}$ for every $q>0$.

By the definition of $\U_d(A)$, the object $DA[m-1]$ is a direct summand
of a finite direct sum $\bigoplus_{j=1}^k\mathbb S_d^{\ell_j}A$. Choose $N\geq1$
so that $N+\ell_j>0$ for every $j$. For $r\geq N$, the object
$\mathbb S_d^r(DA[m-1])$ is a direct summand of
$\bigoplus_{j=1}^k\mathbb S_d^{r+\ell_j}A$, whose terms all lie in
$\D^{\geq d}$. After shifting by $[-(m-1)]$, we obtain
\begin{equation}\label{eq:canonical-orbit-bound}
 \mathbb S_d^r(DA)\in\D^{\geq m+d-1}\qquad(r\geq N).
\end{equation}

For $X\in\modu A$, write $\tau_d X=D\Ext_A^d(X,A)$ for its $d$-Auslander--Reiten translate.
For every $r\geq0$, we have $\tau_d^r(DA)\cong H^0(\mathbb S_d^r(DA))$
by \cite[Lemma~5.5(a)]{IyamaHigher}.
Since $m+d-1>0$, it follows from \eqref{eq:canonical-orbit-bound} that $H^0(\mathbb S_d^r(DA))=0$ for $r\geq N$. Hence
$\tau_d^r(DA)=0$ for all $r\geq N$.
Thus $A$ is $\tau_d$-finite in the sense of
\cite[Definition~1.11]{IyamaHigher}. By \cite[Theorem~1.23]{IyamaHigher},
$\U_d(A)$ is a $d$-cluster tilting subcategory of $\D$. It contains $A$
by definition and $DA[m-1]$ by assumption. It now follows from \Cref{lem:window-restriction-boundary} that $\C=\U_d(A)\cap\mathcal H_m$ is a $d$-cluster tilting subcategory of $\mathcal H_m$.

It remains to find an additive generator of $\C$. By the Krull--Schmidt
property, every indecomposable object of $\U_d(A)$ is isomorphic to
$\mathbb S_d^\ell P$ for some indecomposable projective module $P$.
If $\ell>0$, then $\mathbb S_d^\ell P$ is a summand of
$\mathbb S_d^\ell A\in\D^{\geq d}$ and hence lies outside $\mathcal H_m$.
For $r\geq N$ and $j\in\mathbb Z$, we have
\[
\begin{aligned}
 D H^j(\mathbb S_d^{-r}A)
 &\cong \Hom_{\D}(\mathbb S_d^{-r}A,DA[-j])\\
 &\cong \Hom_{\D}(A,(\mathbb S_d^r(DA))[-j])
 \cong H^{-j}(\mathbb S_d^r(DA)).
\end{aligned}
\]
By \eqref{eq:canonical-orbit-bound}, the last group vanishes for
$j>1-m-d$. Thus $\mathbb S_d^{-r}A\in\D^{\leq1-m-d}$.
And hence $H^j(\mathbb S_d^{-r}P)=0$ for
$j>1-m-d$. As $1-m-d<1-m$, the nonzero object $\mathbb S_d^{-r}P$
lies outside $\mathcal H_m=\D^{[1-m,0]}$.

Consequently, every indecomposable object of $\C$ is isomorphic to
$\mathbb S_d^{-r}P$ with $0\leq r<N$. There are only finitely many
candidates, since $A$ has finitely many indecomposable projectives up to
isomorphism. 
Hence $\C$ has finitely many indecomposable object and there exists an object $T\in\C$ such that $\C=\add T$. 
So $T$ is a $d$-cluster tilting object of $\mathcal H_m$.
By \Cref{thm:window-uniqueness}\textup{(\ref{it:unique-conclusion})},
$\C$ is the unique $d$-cluster tilting subcategory of $\mathcal H_m$.
\end{proof}

\begin{lemma}\label{lem:automatic-trace}
If $\modu A$ admits
a $d$-cluster tilting object $M$, then every $d$-cluster tilting object
$T$ of $\mathcal H_m$ satisfies
$
  (\add T)\cap\modu A=\add M.
$
\end{lemma}

\begin{proof}
Apply \Cref{thm:window-uniqueness}\textup{(\ref{it:unique-conclusion})}
to $T$ in $\mathcal H_m$ and to $M$ in $\mathcal H_1=\modu A$.  We thus obtain $\add T=\U_d(A)\cap\mathcal H_m$ and $\add M=\U_d(A)\cap\mathcal H_1$.
Then we have
$$\add T\cap\modu A=(\U_d(A)\cap\mathcal H_m)\cap\modu A=\U_d(A)\cap\modu A=\add M.$$
\end{proof}

\begin{corollary}\label{cor:finite-window-existence}
Suppose that $\modu A$ admits a
$d$-cluster tilting object $M$. Then $\mathcal H_m$ admits a $d$-cluster
tilting object if and only if $d\mid(m-1)$. In particular, if $m=qd+1$ for some integer $q\geq 0$,
then the unique $d$-cluster tilting subcategory of $\mathcal H_m$ is $\add T_q$, where
\[
 T_q=\bigoplus_{j=0}^{q}M[jd].
\]
\end{corollary}

\begin{proof}
Put $\M=\add M$. Then $\U_d(A)=\M[d\mathbb Z]$ by \Cref{thm:iyama-known}\textup{(\ref{it:iyama-orbit})}.
By \Cref{thm:canonical-orbit-window},
$\mathcal H_m$ admits a $d$-cluster tilting object if and only if
$DA[m-1]\in\M[d\mathbb Z]$. Since $DA$ belongs to
$\M$, the condition $DA[m-1]\in\M[d\mathbb Z]$ holds if and only if $d\mid(m-1)$. 

Now let $m=qd+1$. By \Cref{thm:canonical-orbit-window}, the unique
$d$-cluster tilting subcategory is $\M[d\mathbb Z]\cap\mathcal H_m$.
For a nonzero module $L\in\M$, the shift $L[jd]$
lies in $\mathcal H_m$  when 
$0\leq j\leq q$.
Hence  $\M[d\mathbb Z]\cap\mathcal H_m$ has an  additive generator $
T_q=\bigoplus_{j=0}^{q}M[jd]
$.
\end{proof}

\begin{remark}
The subcategory $\add T_q$ appearing in \Cref{cor:finite-window-existence}
was also considered by J\o rgensen, Klapproth and Sen
\cite[Theorem~3.19]{JorgensenKlapprothSen}, who proved that it is
\mbox{$((d+2)(q+1)-2)$-abelian}. \Cref{cor:finite-window-existence} identifies
this subcategory as the unique $d$-cluster tilting subcategory of
$\mathcal H_{qd+1}(A)$.
\end{remark}

\begin{corollary}\label{thm:block}
Assume $m>d$, and let $M$ be a $d$-cluster
tilting object of $\modu A$. Then $\mathcal H_m$ admits a $d$-cluster
tilting object if and only if $\mathcal H_{m-d}$ does.
For every $d$-cluster tilting object $R$ of $\mathcal H_{m-d}$,
$M\oplus R[d]$ is a $d$-cluster tilting object of $\mathcal H_m$.
\end{corollary}

\begin{proof}
Since $\U_d(A)=(\add M)[d\mathbb Z]$ is stable under $[d]$, we have
\[
 DA[m-1]\in\U_d(A)\quad\Longleftrightarrow\quad DA[m-d-1]\in\U_d(A).
\]
The equivalence now follows by applying \Cref{thm:canonical-orbit-window} to $\mathcal H_m$ and $\mathcal H_{m-d}$.

Now let $R$ be a $d$-cluster tilting object of $\mathcal H_{m-d}$.
Recall that $T_q=\bigoplus_{j=0}^{q}M[jd]$ for $q\geq0$.
By \Cref{cor:finite-window-existence}, we have $m=qd+1$ for some positive integer $q$,
and $\add R=\add T_{q-1}$ because $m-d=(q-1)d+1$.
Thus $\add(M\oplus R[d])=\add(M\oplus T_{q-1}[d])=\add T_q$ and it is
the unique $d$-cluster tilting subcategory of $\mathcal H_m$.
\end{proof}

\begin{corollary}
\label{thm:semisimple}
Let $A$ be semisimple and $S_1,\ldots,S_t$ represent its simple modules up to isomorphism.
Then $\mathcal H_m$
admits a $d$-cluster tilting object if and only if
$d\mid(m-1).$
In particular, if $m=qd+1$ for some nonnegative integer $q$,
then the unique $d$-cluster tilting subcategory of $\mathcal H_m$ is $\add T_{m,d}$, where
\[
T_{m,d}=\bigoplus_{a=1}^{t}\ \bigoplus_{j=0}^{q}S_a[jd].
\]
\end{corollary}

\begin{proof}
Put $M=\bigoplus_{a=1}^{t}S_a$. Since $A$ is semisimple,
we have that $\gldim A=0\leq d$, $\add M=\modu A$ and $M$ is a $d$-cluster tilting
object of $\modu A$.
The conclusion now follows from \Cref{cor:finite-window-existence}.
\end{proof}

\begin{remark}\label[remark]{rem:parameter-ranges}
For a hereditary algebra $A$, \Cref{tab:parameter-ranges} summarizes the
conditions on $m$ and $d$ for the existence of a $d$-cluster tilting
subcategory of $\mathcal H_m(A)$.

\begin{table}[H]
\centering
\small
\setlength{\tabcolsep}{4pt}
\renewcommand{\arraystretch}{1.15}
\begin{tabularx}{\linewidth}{@{}l l Y Y@{}}
\toprule
\textbf{Algebra $A$} & \textbf{Parameters} & \textbf{Existence in $\mathcal H_m(A)$} & \textbf{Evidence} \\
\midrule
Semisimple & $m,d\ge1$ & Exactly when $d\mid(m-1)$. & By \Cref{thm:semisimple}. \\
\midrule
\multirow{4}{*}[-18pt]{\shortstack[l]{Hereditary,\\non-semisimple}}
 & $d=1$ & The unique subcategory is $\mathcal H_m(A)$ itself. & By definition. \\
\addlinespace[4pt]
 & $m=1,\ d\ge2$ & Does not exist. & By \cite[p.~2837]{HuangZhang}. \\
\addlinespace[4pt]
 & $d>m\ge2$ & Does not exist. & By \Cref{cor:hereditary-window-bound}. \\
\addlinespace[4pt]
 & $m\ge d\ge2$ & Depends on $A$, $m$ and $d$. & For connected acyclic quivers, see \mbox{\Cref{thm:typea-classification}}. \\
\bottomrule
\end{tabularx}\par
\smallskip
\raggedright
\setlength{\captionindent}{0pt}
\caption{Parameter ranges for $d$-cluster tilting subcategories of $\mathcal H_m(A)$.}
\label{tab:parameter-ranges}
\end{table}

\end{remark}

\section{Classification for finite connected acyclic quivers}
\label{sec:typea}

Let $B$ be a finite-dimensional algebra. When $\gldim B\leq d$, let $\tau$
denote the Auslander--Reiten translation of $\D=D^b(\modu B)$ and set
\begin{equation}\label{eq:typea-GU}
	G=\tau^{-1}[d-1],
	\qquad
	\U_d=\add\{G^jB\mid j\in\mathbb Z\}.
\end{equation}
Since the Serre functor $\mathbb S$ of $\D$ satisfies $\mathbb S\cong\tau[1]$,
we have $G\cong\mathbb S_d^{-1}$ and hence $\U_d=\U_d(B)$ in the notation of
\Cref{sec:block}.

\subsection{An existence criterion for hereditary algebras}

\begin{proposition}\label{prop:orbit-layers}
Let $B$ be a finite-dimensional hereditary algebra and  $d\geq2$. Then $\Hom_{\D}(G^aB,G^bB)=0$ for $a\neq b$.
\end{proposition}

\begin{proof}
Let $M$ be a $B$-module. The inverse Serre functor is
$\mathbb S^{-1}=\mathbf R\!\Hom_B(DB,-)$. Since $B$ is hereditary,
$\mathbb S^{-1}M$ has cohomology only in degrees $0$ and $1$.
Every bounded complex over $B$ splits in $\D$ as the direct sum of its
shifted cohomology modules. Using $G=\mathbb S^{-1}[d]$, we therefore obtain
\[
 GM\cong\Hom_B(DB,M)[d]\oplus\Ext^1_B(DB,M)[d-1].
\]
Thus applying $G$ to a shifted module increases its shift by $d$ or $d-1$
on each nonzero summand. By induction, for each $r\geq1$,
every indecomposable summand of $G^rB$ is isomorphic to $N[t]$ for some
$B$-module $N$ and some $t\geq r(d-1)>0$.

Suppose first that $a<b$ and put $r=b-a>0$. Applying $G^{-a}$ identifies
$\Hom_{\D}(G^aB,G^bB)$ with $\Hom_{\D}(B,G^rB)$.
For each summand $N[t]$ in the above decomposition of $G^rB$, we have
$\Hom_{\D}(B,N[t])\cong\Ext^t_B(B,N)=0$ since $t>0$ and $B$ is projective.
Hence $\Hom_{\D}(B,G^rB)=0$.

Suppose now that $a>b$ and put $r=a-b>0$. Applying $G^{-b}$ identifies
$\Hom_{\D}(G^aB,G^bB)$ with $\Hom_{\D}(G^rB,B)$.
For each such summand $N[t]$, we have
$\Hom_{\D}(N[t],B)\cong\Hom_{\D}(N,B[-t])=0$ since $N$ and $B$ are
modules and $-t<0$. Hence $\Hom_{\D}(G^rB,B)=0$.
\end{proof}

For each integer $p\geq0$, define the $p$th module slice of $\U_d$ by
\[
 (\U_d)_p=\{M\in\modu B\mid M[p]\in\U_d\}.
\]

\begin{proposition}\label{prop:rigid-window-generator}
Let $B$ be a hereditary algebra and $m\geq1$. If a subcategory
$\C\subseteq\mathcal H_m(B)$ is closed under direct summands and satisfies
$\Hom_{\D}(\C,\C[1])=0$, then $\C$ has an additive generator.
\end{proposition}

\begin{proof}
Let $n$ be the number of isomorphism classes of simple $B$-modules.
Since $B$ is hereditary, each indecomposable object of $\mathcal H_m(B)$
is isomorphic to $M[p]$ for some indecomposable module $M$ and some
integer $0\leq p<m$. Fix such a $p$ and choose any finite family of
pairwise nonisomorphic indecomposable modules $M_1,\ldots,M_q$ such that
$M_i[p]\in\C$ for $1\leq i\leq q$. Put $L=\bigoplus_{i=1}^q M_i$. By additivity,
$L[p]\in\C$, so $\Ext^1_B(L,L)\cong\Hom_{\D}(L[p],L[p+1])=0$.
As $B$ is hereditary, $L$ has projective dimension at most one and hence
is a partial tilting module. By Bongartz's completion lemma,
$L$ is a direct summand of a tilting $B$-module. Such a module has
exactly $n$ pairwise nonisomorphic indecomposable summands, so $q\leq n$
\cite[VI.2.4 and VI.4.4]{AssemSimsonSkowronski}.

Thus at most $n$ isomorphism classes occur for each $p$, and at most $mn$
occur in $\C$. Let $T$ be the direct sum of one representative of each
of these classes. Then $\C=\add T$.
\end{proof}

In particular, if $B$ is hereditary and $d\geq 2$, then every
$d$-cluster tilting subcategory of $\mathcal H_m(B)$ has an additive generator.

\begin{theorem}
\label{thm:typea-window}
Let $B$ be a hereditary algebra, $m\geq1$, and $d\geq2$.
Then the category $\mathcal H_m(B)$ admits a $d$-cluster tilting subcategory
if and only if
$
(\U_d)_{m-1}=\inj B.
$
When such a subcategory exists, it is unique and is given by
$
\C_{m,d}:=\U_d\cap\mathcal H_m(B).
$
\end{theorem}

\begin{proof}
Let $\C$ be a $d$-cluster tilting subcategory of $\mathcal H_m(B)$.
By \Cref{prop:rigid-window-generator}, $\C$ has an additive generator $T$, and hence $T$ is a $d$-cluster tilting object of $\mathcal H_m(B)$.
Since $\gldim B\leq1\leq d$ and $\U_d=\U_d(B)$, \Cref{thm:canonical-orbit-window}
shows that $\mathcal H_m(B)$ admits a $d$-cluster tilting object if and only if $DB[m-1]\in\U_d$.
In this case, $\C_{m,d}=\U_d\cap\mathcal H_m(B)$ is the unique $d$-cluster tilting subcategory.

Since $\inj B=\add DB$, the condition $DB[m-1]\in\U_d$ is equivalent to
$\inj B\subseteq(\U_d)_{m-1}$. 
We show that the condition $DB[m-1]\in\U_d$ also implies $(\U_d)_{m-1}\subseteq\inj B$.
Suppose $DB[m-1]\in\U_d$ holds and let
$M\in(\U_d)_{m-1}$. By the definition, $DB[m-1]$ and
$M[m-1]$ belong to $\U_d$. And they also lie in $\mathcal H_m(B)$, so they belong
to $\C_{m,d}$. By \Cref{thm:canonical-orbit-window}, $\C_{m,d}$ is $d$-cluster
tilting in $\mathcal H_m(B)$ and hence $d$-rigid. Since $d>1$, we obtain
\[
 \Ext_B^1(DB,M)\cong\Hom_{\D}(DB[m-1],M[m])=0.
\]
Since $B$ is hereditary, take an injective resolution
$0\to M\to I^0\to I^1\to0$. As $I^1\in\add DB$, we have
$\Ext_B^1(I^1,M)=0$. Thus the sequence splits, so $M$ is injective.
Hence $(\U_d)_{m-1}=\inj B$, as required.
\end{proof}

For the rest of this section, let $Q$ be a finite connected acyclic quiver
and put $B=\kk Q$. We multiply paths from left to right, so an arrow
$y\to z$ lies in $e_yBe_z$, where $e_x$ denotes the trivial path at $x$.
For each vertex $x$, let $P_x=e_xB$ and $I_x=\mathbb S P_x$ be the
corresponding indecomposable projective and injective right $B$-modules.
Since $\mathbb S\cong\tau[1]$, we have $DB\cong\tau B[1]$.

\begin{lemma}
\label{lem:typea-injective-layer}
Let $m\geq1$ and $d\geq2$ be integers. The following conditions are equivalent.
\begin{enumerate}[label=\textup{(\roman*)}]
\item $(\U_d)_{m-1}=\inj B$.
\item There exists $j\in\mathbb Z$ such that $G^jB\cong DB[m-1]$.
\item There exists $(r,\ell)\in\mathbb Z^2$ such that
$\tau^{-r}B\cong B[\ell]$ and $r(d-1)+\ell=m+d-1$.
\end{enumerate}
\end{lemma}

\begin{proof}
\(\mathrm{(i)}\Rightarrow\mathrm{(ii)}\). For each vertex $x$, the shifted indecomposable injective
$I_x[m-1]$ is a summand of some $G^{j_x}B$.
For any arrow $y\to z$, we have
\[
 \Hom_B(I_z,I_y)\cong\Hom_B(P_z,P_y)\cong e_yBe_z\neq0.
\]
This gives a nonzero map $I_z[m-1]\to I_y[m-1]$, so
$\Hom_{\D}(G^{j_z}B,G^{j_y}B)\neq0$.
It follows from \Cref{prop:orbit-layers} that $j_z=j_y$.
Since $Q$ is connected,
all $j_x$ have a common value $j$. Thus $DB[m-1]$ is a summand of $G^jB$.
Both objects are basic with $n$ indecomposable summands, so they are
isomorphic. This proves (ii).

\(\mathrm{(ii)}\Rightarrow\mathrm{(i)}\). By (ii), $\inj B\subseteq(\U_d)_{m-1}$.
For any indecomposable module $M\in(\U_d)_{m-1}$, the object $M[m-1]$ is
a summand of some $G^aB$. Since $DB$ is a cogenerator, there is a
nonzero map $M[m-1]\to DB[m-1]\cong G^jB$. By \Cref{prop:orbit-layers}, we have $a=j$.
Hence $M[m-1]$ is a summand of $DB[m-1]$, so $M$ is injective.
This proves (i).

\(\mathrm{(ii)}\Leftrightarrow\mathrm{(iii)}\). Since $G=\tau^{-1}[d-1]$
and $DB\cong\tau B[1]$, for every $j\in\mathbb Z$ we have
\[
 G^jB\cong DB[m-1]
 \iff \tau^{-j}B[j(d-1)]\cong\tau B[m]
 \iff \tau^{-(j+1)}B\cong B[m-j(d-1)].
\]
If \textup{(ii)} holds, put $r=j+1$ and $\ell=m-j(d-1)$.
Then $\tau^{-r}B\cong B[\ell]$ and
$r(d-1)+\ell=(j+1)(d-1)+m-j(d-1)=m+d-1$.

Conversely, assume \textup{(iii)} and put $j=r-1$.
Then $\ell=m+d-1-r(d-1)=m-j(d-1)$. Hence
$\tau^{-(j+1)}B\cong B[m-j(d-1)]$, so $G^jB\cong DB[m-1]$.
\end{proof}

\subsection{The period group \texorpdfstring{$\Gamma_Q$}{Γ\_Q}}\label{subsec:quiver-periods}

Keep the notation of \Cref{lem:typea-injective-layer}. Write $Q_0$
for the vertex set of $Q$, so $n=|Q_0|$. To apply that lemma, we
determine all pairs of integers in the set
\[
 \Gamma_Q=\{(r,\ell)\in\mathbb Z^2\mid \tau^{-r}B\cong B[\ell]\}.
\]
Since $\mathbb S\cong\tau[1]$, we have
\begin{equation}\label{eq:acyclic-serre}
 (r,\ell)\in\Gamma_Q
 \quad\Longleftrightarrow\quad
 \mathbb S^r B\cong B[r-\ell].
\end{equation}
In particular, the isomorphism on the right concerns the regular module
as an object of $\D$.

For a Dynkin quiver $Q$, let $h$ be its Coxeter number and let $\omega$
be the involution of its underlying diagram given in
\Cref{tab:dynkin-involutions} (see \cite[\S3.1]{HerschendIyama2011}). We write $\omega(Q)=Q$ if, whenever
there is an arrow $x\to y$ in $Q$, there is also an arrow
$\omega(x)\to\omega(y)$ in $Q$.

\begin{table}[H]
\centering
\small
\renewcommand{\arraystretch}{1.1}
\begin{tabular}{@{}lll@{}}
\toprule
Type & $h$ & Action of $\omega$ \\
\midrule
$A_n$ & $n+1$ & Reverse the order of the vertices along the path \\
$D_n$, $n$ even & $2(n-1)$ & Identity \\
$D_n$, $n$ odd & $2(n-1)$ & Interchange the two short arms \\
$E_6$ & $12$ & Interchange the two arms of length two \\
$E_7$, $E_8$ & $18$, $30$ & Identity \\
\bottomrule
\end{tabular}
\caption[Coxeter numbers and diagram involutions]{Coxeter numbers and
diagram involutions \cite[\S3.1]{HerschendIyama2011}.}
\label{tab:dynkin-involutions}
\end{table}

The two orientations in each row below differ by a single arrow reversal.
\[
\begin{array}{@{}l@{\quad}c@{\qquad}c@{}}
       & \omega(Q)=Q & \omega(Q)\ne Q \\[3pt]
 A_5   & 1\to 2\to 3\leftarrow 4\leftarrow 5
       & 1\to 2\to 3\leftarrow 4\to 5 \\[5pt]
 D_5   & 1\to 2\to 3\,\begin{array}{@{}l@{}}
              \nearrow\,4\\[-2pt]\searrow\,5
            \end{array}
       & 1\to 2\to 3\,\begin{array}{@{}l@{}}
              \nearrow\,4\\[-2pt]\nwarrow\,5
            \end{array}
\end{array}
\]
In type $D_5$, $\omega$ interchanges $4$ and $5$. Thus the image of
$3\to4$ is $3\to5$, which occurs only in the quiver on the left.

By \Cref{thm:typea-window} and \Cref{lem:typea-injective-layer},
the existence of a $d$-cluster tilting subcategory of $\Hm(B)$ depends
on which powers of $\tau$ send $B$ to a shift of itself.
Equation~\eqref{eq:acyclic-serre} relates this question to twisted
fractionally Calabi--Yau algebras.

Let $A$ be a finite-dimensional $\kk$-algebra of finite global dimension,
and let $\mathbb S_A$ be the Serre functor on $D^b(\modu A)$.
Following Herschend and Iyama \cite[Definition~0.3]{HerschendIyama2011},
we say that $A$ is \emph{twisted $\frac{v}{u}$-Calabi--Yau}
(or \emph{twisted $\frac{v}{u}$-CY}), where $v\in\mathbb Z$ and
$u\in\mathbb Z_{>0}$, if there is an isomorphism of functors
\[
 \mathbb S_A^u\cong [v]\circ\varphi^*
\]
for some $\kk$-algebra automorphism $\varphi$ of $A$.  Here $\varphi^*$
twists the right action on each module by $x\cdot_\varphi b=x\varphi(b)$.
If such a relation holds for some $v$ and $u$, we call $A$
\emph{twisted fractionally Calabi--Yau}.  Taking $\varphi=\mathrm{id}_A$
gives the usual $\frac{v}{u}$-CY condition.  The numerator $v$ records
the shift and the denominator $u$ the power of the Serre functor.

\begin{lemma}[Herschend and Iyama]\label{lem:hi-twisted-cy}
\leavevmode
\begin{enumerate}[label=\textup{(\arabic*)},ref=\arabic*]
\item\label{it:hi-regular-module}
\textup{\cite[Proposition~4.3(a)]{HerschendIyama2011}}
Let $A$ be a finite-dimensional $\kk$-algebra of finite global dimension.
For $u\in\mathbb Z_{>0}$ and $v\in\mathbb Z$, $A$ is twisted
$\frac{v}{u}$-CY if and only if $\mathbb S_A^u A\cong A[v]$ in
$D^b(\modu A)$.
\item\label{it:hi-dynkin}
\textup{\cite[Proposition~3.1]{HerschendIyama2011}}
Let $Q$ be a finite connected acyclic quiver. Then $\kk Q$ is twisted
fractionally Calabi--Yau if and only if $Q$ is Dynkin.
\end{enumerate}
\end{lemma}

\begin{lemma}\label{lem:acyclic-half}
\leavevmode
\begin{enumerate}[label=\textup{(\arabic*)}]
\item $\Gamma_Q$ is a subgroup of $\mathbb Z^2$, and the projection
$\pi:\Gamma_Q\to\mathbb Z$ onto the first coordinate is injective.
\item If $Q$ is not Dynkin, then $\Gamma_Q=\{(0,0)\}$.
\end{enumerate}
\end{lemma}

\begin{proof}
\textup{(1)} Clearly $(0,0)\in\Gamma_Q$.  Let $(r,\ell),(s,t)\in\Gamma_Q$.
Since $\tau^{-s}B\cong B[t]$, we have $\tau^s B\cong B[-t]$.
As $\tau$ commutes with shifts,
\[
 \tau^{-(r-s)}B\cong\tau^{-r}(B[-t])\cong B[\ell-t].
\]
Thus $\Gamma_Q$ is closed under subtraction and hence is a subgroup
of $\mathbb Z^2$.  If $(0,\ell)\in\ker\pi$, then $B\cong B[\ell]$.
Comparing cohomology gives $\ell=0$, so $\pi$ is injective.

\textup{(2)} Assume that $Q$ is not Dynkin and suppose that
$(r,\ell)\in\Gamma_Q$ is nonzero.  By \textup{(1)}, $r\ne0$.
Replacing $(r,\ell)$ by $(-r,-\ell)$ if necessary, we may assume
$r>0$.  By \eqref{eq:acyclic-serre},
$\mathbb S^r B\cong B[r-\ell]$.
Since $B$ is hereditary, it follows from
\Cref{lem:hi-twisted-cy}\textup{(\ref{it:hi-regular-module})}
that $B$ is twisted $\frac{r-\ell}{r}$-CY. Hence $Q$ is Dynkin by
\Cref{lem:hi-twisted-cy}\textup{(\ref{it:hi-dynkin})}, a contradiction.
\end{proof}

\pagebreak[2]
Note that if $Q$ is Dynkin and $\omega(Q)=Q$, then $h$ is even.

\begin{lemma}\label{lem:acyclic-periods}
Let $Q$ be a Dynkin quiver. Then
\begin{equation}\label{eq:acyclic-pair}
 \Gamma_Q=
 \begin{cases}
 \mathbb Z(h/2,1),&\omega(Q)=Q,\\
 \mathbb Z(h,2),&\omega(Q)\ne Q.
 \end{cases}
\end{equation}
\end{lemma}

\begin{proof}
For $Q=A_1$, $h=2$ and $\mathbb S\cong\mathrm{Id}$, so
\eqref{eq:acyclic-serre} gives $\Gamma_Q=\mathbb Z(1,1)$.

For $Q\ne A_1$, let $h_B$ be the least positive integer such that
$\mathbb S^{h_B}B\cong B[-s_B]$ for some $s_B\in\mathbb Z$.
By Chan, Iyama and Marczinzik
\cite[Example~5.10]{ChanIyamaMarczinzik}
(whose involution $\nu_\Delta$ is our $\omega$),
\[
 (h_B,-s_B)=
 \begin{cases}
 (h/2,h/2-1),&\omega(Q)=Q,\\
 (h,h-2),&\omega(Q)\ne Q.
 \end{cases}
\]
By \eqref{eq:acyclic-serre}, $(h_B,h_B+s_B)\in\Gamma_Q$ and $h_B$
is the least positive element of $\pi(\Gamma_Q)$.
Hence $h_B$ generates this subgroup of $\mathbb Z$, so $\pi(\Gamma_Q)=h_B\mathbb Z$.
Since $\pi$ is injective by \Cref{lem:acyclic-half}\textup{(1)}, each
$ah_B$ with $a\in\mathbb Z$ has the unique preimage $a(h_B,h_B+s_B)$.
Thus $\Gamma_Q=\mathbb Z(h_B,h_B+s_B)$.
\end{proof}

\subsection{The classification and the basic generator}

As observed in \Cref{rem:parameter-ranges}, for $Q\ne A_1$, it remains
to consider only the range $m\geq d\geq 2$. Nevertheless, the following
theorem gives a uniform classification for all $m\geq 1$ and $d\geq 2$,
including the case $Q=A_1$.

\begin{theorem}[Classification for connected acyclic quivers]\label{thm:typea-classification}
Let $m\geq1$ and $d\geq2$. The category $\Hm(B)$ admits a
$d$-cluster tilting subcategory if and only if $Q$ is Dynkin and
$P_Q(d)\mid m+d-1$, where
\[
 P_Q(d)=
 \begin{cases}
 \dfrac{h}{2}(d-1)+1,&\omega(Q)=Q,\\[3pt]
 h(d-1)+2,&\omega(Q)\ne Q.
 \end{cases}
\]
Whenever it exists, the subcategory is unique and equals
$\C_{m,d}=\U_d\cap\mathcal H_m(B)$.
\end{theorem}

\begin{proof}
Suppose first that $Q$ is not Dynkin. If $\Hm(B)$ admits a
$d$-cluster tilting subcategory, then by \Cref{thm:typea-window} and
\Cref{lem:typea-injective-layer}, there exists $(r,\ell)\in\Gamma_Q$
such that $r(d-1)+\ell=m+d-1$. By \Cref{lem:acyclic-half}\textup{(2)},
we have $(r,\ell)=(0,0)$. Hence $m+d-1=0$, contrary to $m\geq1$ and $d\geq2$.
Thus, if $Q$ is not Dynkin, $\Hm(B)$ admits no $d$-cluster tilting subcategory.

Now suppose that $Q$ is Dynkin. By \Cref{thm:typea-window} and
\Cref{lem:typea-injective-layer}, $\Hm(B)$ admits a
$d$-cluster tilting subcategory if and only if there exists
$(r,\ell)\in\Gamma_Q$ such that
\begin{equation}\label{eq:acyclic-sum}
 r(d-1)+\ell=m+d-1.
\end{equation}
Suppose first that $\Hm(B)$ admits a $d$-cluster tilting subcategory.
Choose $(r,\ell)\in\Gamma_Q$ satisfying \eqref{eq:acyclic-sum}.
By \Cref{lem:acyclic-periods}, there exists an integer $a$ such that
\[
 (r,\ell)=
 \begin{cases}
 (ah/2,a),&\omega(Q)=Q,\\
 (ah,2a),&\omega(Q)\ne Q.
 \end{cases}
\]
In either case we have $m+d-1=r(d-1)+\ell=aP_Q(d)$.
Hence $P_Q(d)\mid m+d-1$. Since $m+d-1>0$ and $P_Q(d)>0$, we have $a\geq1$.

Conversely, assume that $P_Q(d)\mid m+d-1$. Put $a=(m+d-1)/P_Q(d)$
and define $(r,\ell)$ by the above formula. Then $(r,\ell)\in\Gamma_Q$
by \Cref{lem:acyclic-periods} and $r(d-1)+\ell=aP_Q(d)=m+d-1$.
Thus $\Hm(B)$ admits a $d$-cluster tilting subcategory.
By \Cref{thm:typea-window}, it is unique and equals $\U_d\cap\Hm(B)$.
\end{proof}

\begin{corollary}\label{cor:acyclic-generator}
Let $m\geq1$ and $d\geq2$. Suppose that $\Hm(B)$ admits a
$d$-cluster tilting subcategory. Put
\[
 r=\frac{h(m+d-1)}{h(d-1)+2}.
\]
Then $r$ is a positive integer and the unique $d$-cluster tilting
subcategory of $\Hm(B)$ is $\C_{m,d}=\add T_{m,d}$, where
\[
 T_{m,d}=\bigoplus_{i=0}^{r-1}G^iB.
\]
Moreover, $T_{m,d}$ is basic and has exactly $rn$ pairwise
nonisomorphic indecomposable summands.
\end{corollary}

\begin{proof}
By \Cref{thm:typea-classification}, $Q$ is Dynkin and
$\C_{m,d}=\U_d\cap\Hm(B)$. Choose $(s,\ell)\in\Gamma_Q$ such that
$s(d-1)+\ell=m+d-1$ as in \eqref{eq:acyclic-sum}.
Since $2s=h\ell$ by \eqref{eq:acyclic-pair}, we have
$s(h(d-1)+2)=h(m+d-1)$. Hence $r=s$ is a positive integer.
Taking $j=r-1$ as in the proof
of \(\mathrm{(iii)}\Rightarrow\mathrm{(ii)}\) in
\Cref{lem:typea-injective-layer}, we obtain $G^{r-1}B\cong DB[m-1]$.

We now show that $\C_{m,d}=\add T_{m,d}$. By the Krull--Schmidt property,
every indecomposable object of $\U_d$ is isomorphic to $G^iP_x$ for
some $i\in\mathbb Z$ and $x\in Q_0$. Fix $x\in Q_0$. Since $B$ is
hereditary, we can write $G^iP_x\cong M_i[t_i]$ for each $i\in\mathbb Z$,
where $M_i$ is an indecomposable $B$-module and $t_i\in\mathbb Z$.
Since $GM_i$ is indecomposable, it follows from the decomposition
in the proof of \Cref{prop:orbit-layers} that $t_{i+1}-t_i$ is either
$d-1$ or $d$. Hence $t_i<t_{i+1}$ since $d\geq2$.
We have $t_0=0$ and $t_{r-1}=m-1$, as $G^{r-1}P_x$ is a direct
summand of $DB[m-1]$. Thus $G^iP_x$ belongs to $\Hm(B)$ if and only
if $0\leq i\leq r-1$. It follows that $\C_{m,d}=\add T_{m,d}$.

For $i\ne j$, we have $\Hom_{\D}(G^iB,G^jB)=0$ by \Cref{prop:orbit-layers}.
Hence $G^iB$ and $G^jB$ have no common indecomposable summand up to
isomorphism. Since $G$ is an autoequivalence and $B$ is basic with $n$
indecomposable summands, $T_{m,d}$ is basic with exactly $rn$ pairwise
nonisomorphic indecomposable summands.
\end{proof}

\subsection{Examples}

\noindent\textbf{Types $A_2$ and $A_3$.}
\Cref{tab:typea-small-objects,tab:typea-small-objects-three} give the
basic objects $T_{m,d}$ of \Cref{cor:acyclic-generator} for $d=2$ and
$d=3$, respectively. In each case we take the least admissible $m$.
Here $S_i$ denotes the simple top of $P_i$.

\begin{table}[H]
\centering
\small
\setlength{\tabcolsep}{3pt}
\renewcommand{\arraystretch}{1.15}
\begin{tabular*}{\linewidth}{@{}l@{\extracolsep{\fill}}ccccl@{}}
\toprule
Quiver $Q$ & $h$ & $P_Q(2)$ & $m$ & $r$ & Basic $2$-cluster tilting object in $\mathcal H_m(B)$ \\
\midrule
$1\to2$ & $3$ & $5$ & $4$ & $3$ &
$\begin{aligned}
  &P_1\oplus S_2\oplus S_1[1]\\
  &{}\oplus S_2[2]\oplus S_1[3]\oplus I_2[3]
\end{aligned}$ \\
\midrule
$1\to2\to3$ & $4$ & $6$ & $5$ & $4$ &
$\begin{aligned}
  &P_1\oplus P_2\oplus S_3\\
  &{}\oplus I_2[1]\oplus S_2[1]\oplus S_1[2]\oplus S_3[2]\\
  &{}\oplus P_2[3]\oplus S_2[3]\\
  &{}\oplus S_1[4]\oplus I_2[4]\oplus I_3[4]
\end{aligned}$ \\
\midrule
$1\to2\leftarrow3$ & $4$ & $3$ & $2$ & $2$ &
$\begin{aligned}
  &P_1\oplus S_2\oplus P_3\\
  &{}\oplus S_1[1]\oplus I_2[1]\oplus S_3[1]
\end{aligned}$ \\
\midrule
$1\leftarrow2\to3$ & $4$ & $3$ & $2$ & $2$ &
$\begin{aligned}
  &S_1\oplus P_2\oplus S_3\\
  &{}\oplus I_1[1]\oplus S_2[1]\oplus I_3[1]
\end{aligned}$ \\
\bottomrule
\end{tabular*}
\caption{Some basic $2$-cluster tilting objects for types $A_2$ and $A_3$.}
\label{tab:typea-small-objects}
\end{table}

\begin{table}[H]
\centering
\small
\setlength{\tabcolsep}{3pt}
\renewcommand{\arraystretch}{1.15}
\begin{tabular*}{\linewidth}{@{}l@{\extracolsep{\fill}}ccccl@{}}
\toprule
Quiver $Q$ & $h$ & $P_Q(3)$ & $m$ & $r$ & Basic $3$-cluster tilting object in $\mathcal H_m(B)$ \\
\midrule
$1\to2$ & $3$ & $8$ & $6$ & $3$ &
$\begin{aligned}
  &P_1\oplus S_2\oplus S_1[2]\\
  &{}\oplus S_2[3]\oplus S_1[5]\oplus I_2[5]
\end{aligned}$ \\
\midrule
$1\to2\to3$ & $4$ & $10$ & $8$ & $4$ &
$\begin{aligned}
  &P_1\oplus P_2\oplus S_3\\
  &{}\oplus I_2[2]\oplus S_2[2]\oplus S_3[3]\\
  &{}\oplus S_1[4]\oplus P_2[5]\oplus S_2[5]\\
  &{}\oplus S_1[7]\oplus I_2[7]\oplus I_3[7]
\end{aligned}$ \\
\midrule
$1\to2\leftarrow3$ & $4$ & $5$ & $3$ & $2$ &
$\begin{aligned}
  &P_1\oplus S_2\oplus P_3\\
  &{}\oplus S_1[2]\oplus I_2[2]\oplus S_3[2]
\end{aligned}$ \\
\midrule
$1\leftarrow2\to3$ & $4$ & $5$ & $3$ & $2$ &
$\begin{aligned}
  &S_1\oplus P_2\oplus S_3\\
  &{}\oplus I_1[2]\oplus S_2[2]\oplus I_3[2]
\end{aligned}$ \\
\bottomrule
\end{tabular*}
\caption{Some basic $3$-cluster tilting objects for types $A_2$ and $A_3$.}
\label{tab:typea-small-objects-three}
\end{table}

\medskip
\noindent\textbf{Types $D_4$ and $D_5$.}
In \Cref{tab:typed-small-objects} we take $d=2$ and the least admissible
$m$ for each orientation. In type $D_4$, $\omega$ is the identity, so
$P_Q(2)=4$ for every orientation. In type $D_5$, $\omega$ interchanges
$4$ and $5$. Reversing the arrow $3\to5$ in the third row changes
$P_Q(2)$ from $5$ to $10$ and the number of indecomposable summands
from $20$ to $40$. We write $M_{a_1\cdots a_n}$ for the indecomposable
$B$-module with dimension vector $(a_1,\ldots,a_n)$ in vertex order.

\begin{table}[H]
\centering
\small
\setlength{\tabcolsep}{3pt}
\renewcommand{\arraystretch}{1.15}
\begin{tabular*}{\linewidth}{@{}l@{\extracolsep{\fill}}ccccl@{}}
\toprule
Quiver $Q$ & $h$ & $P_Q(2)$ & $m$ & $r$ & Basic $2$-cluster tilting object in $\mathcal H_m(B)$ \\
\midrule
$1\to2\,\begin{array}{@{}l@{}}\nearrow\,3\\[-2pt]\searrow\,4\end{array}$
& $6$ & $4$ & $3$ & $3$ &
$\begin{aligned}
  &P_1\oplus P_2\oplus S_3\oplus S_4\\
  &{}\oplus(S_2\oplus M_{1211}\oplus M_{0101}\oplus M_{0110})[1]\\
  &{}\oplus(S_1\oplus I_2\oplus I_3\oplus I_4)[2]
\end{aligned}$ \\
\midrule
$1\to2\,\begin{array}{@{}l@{}}\nearrow\,3\\[-2pt]\nwarrow\,4\end{array}$
& $6$ & $4$ & $3$ & $3$ &
$\begin{aligned}
  &P_1\oplus P_2\oplus S_3\oplus P_4\\
  &{}\oplus(S_2\oplus M_{1211}\oplus M_{0101}\oplus M_{1100})[1]\\
  &{}\oplus(S_1\oplus I_2\oplus I_3\oplus S_4)[2]
\end{aligned}$ \\
\midrule
$1\to2\to3\,\begin{array}{@{}l@{}}\nearrow\,4\\[-2pt]\searrow\,5\end{array}$
& $8$ & $5$ & $4$ & $4$ &
$\begin{aligned}
  &P_1\oplus P_2\oplus P_3\oplus S_4\oplus S_5\\
  &{}\oplus(S_3\oplus M_{11211}\oplus M_{01211}\oplus M_{00101}\oplus M_{00110})[1]\\
  &{}\oplus(S_2\oplus M_{01100}\oplus M_{12211}\oplus M_{01110}\oplus M_{01101})[2]\\
  &{}\oplus(S_1\oplus I_2\oplus I_3\oplus I_4\oplus I_5)[3]
\end{aligned}$ \\
\midrule
$1\to2\to3\,\begin{array}{@{}l@{}}\nearrow\,4\\[-2pt]\nwarrow\,5\end{array}$
& $8$ & $10$ & $9$ & $8$ &
$\begin{aligned}
  &P_1\oplus P_2\oplus P_3\oplus S_4\oplus P_5\\
  &{}\oplus(S_3\oplus M_{11211}\oplus M_{01211}\oplus M_{00101}\oplus M_{01100})[1]\\
  &{}\oplus(S_2\oplus M_{01101}\oplus M_{12211}\oplus M_{01111}\oplus I_4)[2]\\
  &{}\oplus(S_1\oplus I_2\oplus I_3\oplus M_{11100})[3]\\
  &{}\oplus(S_4\oplus S_5)[4]\\
  &{}\oplus(P_1\oplus P_2\oplus P_3\oplus S_3)[5]\\
  &{}\oplus(M_{00101}\oplus M_{11211}\oplus M_{01211}\oplus P_5\oplus M_{01111})[6]\\
  &{}\oplus(S_2\oplus M_{01101}\oplus M_{12211}\oplus M_{01100}\oplus M_{11100})[7]\\
  &{}\oplus(S_1\oplus I_2\oplus I_3\oplus I_4\oplus S_5)[8]
\end{aligned}$ \\
\bottomrule
\end{tabular*}
\caption{Some basic $2$-cluster tilting objects for types $D_4$ and $D_5$.}
\label{tab:typed-small-objects}
\end{table}

\section*{Acknowledgments}
We sincerely thank Professor Yu~Zhou for his helpful suggestions.

\end{document}